\documentclass[11pt]{article}
\usepackage{inputenc}
\usepackage[colorlinks=true, bookmarksnumbered=true, bookmarksopen=true,
bookmarksopenlevel=3, pdfstartview=FitH, linkcolor=cyan, pdfmenubar=true,
pdftoolbar=true, bookmarks=true,citecolor=cyan, urlcolor=magenta,
filecolor=cyan,menucolor=black,plainpages=false,pdfpagelabels]{hyperref}
\usepackage[lmargin=2cm,tmargin=2cm,bmargin=2cm,rmargin=2cm]{geometry}
\usepackage{lineno,hyperref}
\usepackage{amsfonts}
\usepackage{amsmath,amssymb}
\usepackage{mathtools}
\usepackage{color}
\usepackage{amsmath,amssymb}
\usepackage{amsthm}
\usepackage{amsfonts}
\usepackage{tikz}
\usepackage{pstricks}
\usepackage{pstricks-add}
\usepackage{pst-all,pst-math,pst-plot}
\usepackage{textcomp}
\usepackage{graphicx,color}
\usepackage{graphicx}
\usepackage{fancyhdr,ifthen}

\usetikzlibrary{matrix}

\newtheorem{theorem}{Theorem}[section]
\newtheorem{lemma}[theorem]{Lemma}
\newtheorem{corollary}[theorem]{Corollary}
\newtheorem{proposition}[theorem]{Proposition}

\newtheorem{remark}[theorem]{Remark}

\numberwithin{equation}{section}

\newcommand{\R}{\mathbb{R}}

\allowdisplaybreaks

\begin{document}

\title{Cusp formation for the Hoang-Radosz equation\\
\vspace{0.4cm}}
\author{
{You Li$^1$}, {Wanwan Zhang$^2$} {\thanks{{Corresponding author. }\newline
{E-mail addresses: thu3141@126.com (Y. Li),
zhangww@jxnu.edu.cn (W. W. Zhang).}
}}\\
\\
{\small $^{1}$ School of Mathematics and Computational Science, Xiangtan University, } \\
{\small {Xiangtan, 411105, Hunan, P. R. China.}}\\
{\small $^{2}$ School of Mathematics and Statistics, Jiangxi Normal University,} \\
{\small {Nanchang, 330022, Jiangxi, P. R. China.}}
}
\date{}
\maketitle
\begin{abstract}
Hoang and Radosz (Arch. Ration. Mech. Anal. 224 (2017) 1021-1036) studied a nonlocal active scalar equation, and proved that either a cusp- or needle-like singularity forms in finite time.
In their context, the authors observed that a suitable lower bound (of the Lagrangian stretching)
\begin{align*}
\phi(x,T_s)\geq c_0x^p
\end{align*}
with $c_0>0$, $p>1$ would suffice to exclude the needle scenario.

We exclude the needle scenario for every nonnegative, nonincreasing, compactly supported $C^2$ initial profile with a nondegenerate maximum at the origin. An explicit power lower bound for the Lagrangian stretching, uniform up to the first singular time, ensures that the terminal flow remains strictly increasing and that the scalar converges uniformly to a continuous profile. The main tool is an exact first integral linking the spatial logarithmic derivative of the stretching to the logarithmic elasticity of the flow map. This identity reduces the terminal geometry to a scalar spatial ODE: a constant supersolution yields noncollapse, and a phase-line argument selects the universal logarithmic cusp exponent $2/R_\ast\approx0.5693362741$, where $R_\ast>1$ solves $R_\ast-1=2\log R_\ast$. Under an additional local H\"older condition on the initial second derivative, we obtain a positive finite cusp amplitude, an explicit remainder, a derivative asymptotic, and a uniform critical H\"older bound. We also characterize the terminal profile and singular time by a spatial boundary-value problem and give explicit admissible examples. An independent two-point argument separates needle exclusion from the finer selection of the cusp exponent.

\
\vspace{0.2cm}


\vspace{0.2cm}

\end{abstract}
\tableofcontents
\
\setlength{\headheight}{14.5pt} \setlength{\headwidth}{\textwidth} %
\pagestyle{fancy} \fancyhf{} \renewcommand{\headrulewidth}{0pt}
\chead{\ifthenelse{\isodd{\value{page}}}{Cusp formation for the HR equation}{You Li, Wanwan Zhang}} \rhead{\thepage}
\newpage
\section{Introduction and main results}
\hskip\parindent
We consider the nonlinear, nonlocal active scalar equation
\begin{align}\label{HR}
\begin{cases}
\partial_t\theta+u\partial_y\theta= 0, &\, (y,t)\in \mathbb{R}_+\times(0,\infty),\\
u_y(y,t)=\int_y^\infty \frac{\theta_y(z,t)}{z}dz,~u(0,t)=0,\\
\theta(y,0)=\theta_0(y),&\, y\in \mathbb{R}_+,
\end{cases}
\end{align}
where $\mathbb{R}_+=[0,\infty)$. Hoang and Radosz \cite{[Hoang-Radosz]} introduced this model to study the mechanism of singularity formation
in the C\'{o}rdoba-C\'{o}rdoba-Fontelos (CCF) equation
\begin{align}\label{CCF}
\begin{cases}
\partial_t\theta-H\theta\partial_y\theta= 0, &\, (y,t)\in \mathbb{R}\times\mathbb{R}_+,\\
\theta(y,0)=\theta_0(y),&\, y\in \mathbb{R}.
\end{cases}
\end{align}
Here the Hilbert transform $H$ is defined by
\begin{align*}
\mathcal{H}\theta(y,t)
=\frac{1}{\pi}P.V.\int\limits_{\mathbb{R}}\frac{\theta(z,t)}{y-z}dz.
\end{align*}
With this convention the transport velocity in \eqref{CCF} is $-H\theta$.
The CCF equation was studied by C\'{o}rdoba, C\'{o}rdoba and Fontelos  \cite{[Cordoba-Cordoba-Fontelos05]} as a one-dimensional analogue of the 2D surface quasigeostrophic equation; see Constantin, Majda and Tabak \cite{[Constantin-Majda-Tabak]} for the SQG setting.

Finite-time loss of smoothness for the CCF equation \eqref{CCF} is well established.
C\'ordoba, C\'ordoba and Fontelos \cite{[Cordoba-Cordoba-Fontelos05]} proved finite-time singularity formation for smooth, nonnegative, even, compactly supported initial data with a maximum at the origin; see also \cite{[Cordoba-Cordoba-Fontelos06]}.
The blow-up proof in \cite{[Cordoba-Cordoba-Fontelos05]} used a nonlinear weighted inequality for the Hilbert transform to force concentration.
Kiselev \cite{[Kiselev]} developed a real-variable approach under symmetry and monotonicity assumptions, and Castro and C\'{o}rdoba \cite{[Castro-Cordoba]} also provided a short blow-up argument by considering even functions and by observing $\mathcal{H}(\mathcal{H}ff_{yy})(0)\geq0$.
Later,  Silvestre and Vicol \cite{[Silvestre-Vicol]} gave four elegant blow-up arguments, based on a nonlocal identity, telescoping estimates, a De Giorgi-type iteration, and barriers.
Finally, Li and Rodrigo \cite{[Li-Rodrigo20]} obtained further pointwise inequalities for the Hilbert transform, an elementary proof of the nonlinear weighted inequality in \cite{[Cordoba-Cordoba-Fontelos05]}, and weighted and nonlinear extensions.

 However, the precise way in which singularities form for the CCF equation is less well understood.
 A particularly simple scenario is to consider smooth, even solutions whose initial profile has a single nondegenerate maximum and decays sufficiently quickly at infinity.
 Numerical simulations \cite{[Cordoba-Cordoba-Fontelos05]} suggest that a cusp forms at the singular time $T_s$, with the formal asymptotic
\begin{align*}
\theta_0(0)-\theta(y,T_s)\sim C|y|^{1/2}~~~~(y\rightarrow0),~C>0.
\end{align*}
This suggested asymptotic should be distinguished from the formal $C^{1/2}$ a priori estimate conjectured by Silvestre and Vicol \cite[Section~7]{[Silvestre-Vicol]}; a H\"older bound alone does not imply an exact power-law asymptotic.
More recently, Castro, Enciso and Fern\'andez \cite{[Castro-Enciso-Fernandez]} proved that the solution to \eqref{CCF} with the analytic datum $\theta_0(x)=(1+x^2)^{-1}$ develops a finite-time singularity while remaining uniformly bounded in $C^{2/5}$. The authors also proved divergence of the $C^{2/3}$ seminorms of the scalar and velocity. This result concerns the full Hilbert-transform model and does not identify its optimal H\"older exponent.

Hoang and Radosz \cite{[Hoang-Radosz]} simplified the analysis by deriving \eqref{HR} from the CCF equation through a hyperbolic approximation, following the ideas of Kiselev and \v Sver\'ak \cite{[Kiselev-Sverak]}. The authors proved that solutions of \eqref{HR} blow up in finite time, forming either a cusp-like or a needle-like singularity. A related singularity formation result for the different $\alpha$-patch model studied in \cite{[Dong-Li]} was obtained in \cite{[Hoang-Radosz19]}.

Hoang and Radosz \cite[Remark~3]{[Hoang-Radosz]} left open whether a needle-like discontinuity can actually form, or whether a cusp is obtained at the singular time. In this paper we answer this question for the initial-data class specified below. We first introduce the assumptions and notation used throughout the paper.
\subsection{Assumptions and notation}\label{sucsec:Assumptions and notation}
Throughout the paper, we assume
\begin{align}\label{eq:data}
\theta_0\in C^2_c(\mathbb{R}_+),~\theta_0\geq0,~\theta'_0\leq0,~\theta'_0(0)=0,~\theta''_0(0)<0.
\end{align}
Here $C_c^2(\R_+)$ denotes twice continuously differentiable functions on the half-line with compact support, with derivatives at zero understood from the right.
 Choose $a>0$ such that $\theta_0\equiv0$ on $[a,\infty)$. Taylor expansion gives
\begin{align}\label{eq:quadratic}
\theta_0(x)=\theta_0(0)+\frac{1}{2}\theta''_0(0)x^2+o(x^2),~~~\theta'_0(x)=\theta''_0(0)x+o(x)~~~(x\downarrow0).
\end{align}
In particular, $\theta_0(0)-\theta_0(x)>0$ for every $x>0$: the derivative is strictly negative sufficiently close to the origin, and the profile is nonincreasing thereafter.

Define the initial-profile ratio
\begin{align*}
k(x):=\frac{x(-\theta'_0(x))}{\theta_0(0)-\theta_0(x)},~~~K:=\sup_{x>0}k(x).
\end{align*}
It is the logarithmic growth rate of the initial deficit.
By \eqref{eq:quadratic}, we have
\begin{align*}
\lim_{x\downarrow0}k(x)=\lim_{x\downarrow0}\frac{x(-\theta''_0(0)x+o(x))}{-\frac{1}{2}\theta''_0(0)x^2+o(x^2)}=2.
\end{align*}
Away from the origin, $k$ is continuous, and it vanishes beyond the support of $\theta_0'$. Thus $2\le K<\infty$.
For $K\geq2$, let $R_K>1$ be the unique nontrivial root of
\begin{align}\label{eq:RK}
R_K-1=K\log R_K,
\end{align}
and set
\begin{equation*}
 f_K(s):=1-e^s+Ks,~S_K:=\log R_K.
\end{equation*}
To verify uniqueness, note that
\begin{align*}
f_K(0)=0,\qquad f_K'(s)=K-e^s,\qquad f_K''(s)=-e^s<0.
\end{align*}
The derivative at the origin is positive, vanishes once at $\log K$, and is negative thereafter. Hence $f_K$ has precisely two nonnegative zeros, $0$ and $S_K$, is positive on $(0,S_K)$ and negative on $(S_K,\infty)$. The equation $f_K(S_K)=0$ is exactly \eqref{eq:RK}.
We write
\begin{align*}
R_\ast:=R_2,~S_\ast:=\log R_\ast.
\end{align*}
Since $f_2(\log2)=2\log2-1>0$, we have $R_*>2$. Also $f_K(S_*)=(K-2)S_*\ge0$, so $S_K\ge S_*$. Consequently,
\begin{align*}
2S_K\ge2S_*=R_*-1>1,\qquad R_K\geq R_\ast>2.
\end{align*}

Following \cite{[Hoang-Radosz]}, we use Lagrangian flow and its stretching:
\begin{align*}
\Phi_t(x,t)=u(\Phi(x,t),t),~\Phi(x,0)=x,~\phi(x,t):=\Phi_x(x,t),~\varepsilon(t):=\phi(0,t).
\end{align*}
The variable $x$ is the initial particle label, while $y=\Phi(x,t)$ is its physical position. The stretching is the one-dimensional Jacobian and initially equals~$1$.
Let $[0,T_s)$ be the maximal classical existence interval from the local theory in \cite{[Hoang-Radosz]}; we write $T:=T_s$. A subscript $T$ denotes a terminal limit.
We also define
\begin{equation}\label{eq:Sdef}
 R(x,t):=\frac{x\phi(x,t)}{\Phi(x,t)},\qquad S(x,t):=\log R(x,t).
\end{equation}
Thus
\begin{align*}
\frac{d\log\Phi}{d\log x}=\frac{x\Phi_x}{\Phi}=R.
\end{align*}
 This relative growth rate is often called an elasticity.
For an exact power map $\Phi=Cx^r$, it equals $r$, so its limiting value records a possible local power exponent.

For $0<\gamma\leq1$, the H\"{o}lder seminorm on the half-line is
\begin{align*}
[f]_{C^\gamma}=\sup_{y\ne z\geq0}\frac{|f(y)-f(z)|}{|y-z|^\gamma}.
\end{align*}
We use $C$ for a positive constant that may change from line to line; its dependence on fixed parameters is indicated when needed.
\subsection{Main results}
\begin{theorem}
\label{thm:needle}
Under the assumption \eqref{eq:data},
for every $0\leq x\leq a$ and $0\leq t<T$,
\begin{align}\label{eq:globalLower}
\phi(x,t)\geq\Big(1-\frac{\theta_0(x)}{\theta_0(0)}\Big)^{\log R_K},~~~~~~~\phi(x,t)\geq\Big(\frac{x}{a}\Big)^{R_K-1}.
\end{align}
Both bounds pass to the terminal limit.
Consequently, $\Phi_T$ is a strictly increasing homeomorphism of $[0,\infty)$ onto itself, with a $C^2$ inverse on $(0,\infty)$, and
\begin{equation*}\label{eq:terminaltheta}
 \theta_T(y)=\theta_0(\Phi_T^{-1}(y))\in C([0,\infty))\cap C^2((0,\infty)).
\end{equation*}
The convergence $\theta(\cdot,t)\to\theta_T$ is uniform. In particular,
\begin{equation*}
 \lim_{y\downarrow0}\theta_T(y)=\theta_T(0)=\theta_0(0).
\end{equation*}
\end{theorem}
\begin{theorem}
\label{thm:log}
Under the same $C^2$ assumptions, we have
\begin{align}
 \lim_{x\downarrow0}\frac{\log\phi_T(x)}{\log x}=R_\ast-1,\label{eq:elasticlimit}\\
\lim_{x\downarrow0}\frac{\log\Phi_T(x)}{\log x}=R_\ast.\label{eq:PhiLog}
\end{align}
The terminal deficit has the exponent $2/R_\ast$:
\begin{align}
\lim_{y\downarrow0}\frac{\log\bigl(\theta_0(0)-\theta_T(y)\bigr)}{\log y}=\frac{2}{R_\ast},\label{eq:logcusp}\\
\lim_{y\downarrow0}
 \frac{\log\bigl(-\partial_y\theta_T(y)\bigr)}{\log y}=\frac{2}{R_\ast}-1.\label{eq:logcusp-derivative}
\end{align}
\end{theorem}
\begin{theorem}
\label{thm:precise}
Assume in addition that $\theta''_0$ is H\"{o}lder continuous at the origin with the exponent $\alpha\in(0,1]$, in the sense that
$|\theta''_0(x)-\theta''_0(0)|\leq Cx^\alpha$ near the origin. Then there exists a constant $\mathcal{A}>0$ such that, as $x\downarrow0$,
\begin{align}
\phi_T(x)=\mathcal{A}x^{R_\ast-1}(1+O(x^\alpha)),\label{eq:phiAsym}\\
\Phi_T(x)=\frac{\mathcal{A}}{R_\ast}x^{R_\ast}(1+O(x^\alpha)).\label{eq:PhiAsym}
\end{align}
Consequently, as $y\downarrow0$,
\begin{align}
\theta_0(0)-\theta_T(y)=-\frac {\theta''_0(0)}{2}\Big(\frac{R_\ast}{\mathcal{A}}\Big)^{\frac{2}{R_\ast}} y^{\frac{2}{R_\ast}}(1+O(y^{\frac{\alpha}{R_\ast}})),\label{eq:thetaAsym}\\
-\partial_y\theta_T(y)=-\frac{\theta''_0(0)}{R_\ast}\Big(\frac{R_\ast}{\mathcal{A}}\Big)^{\frac{2}{R_\ast}} y^{\frac{2}{R_\ast}-1}(1+O(y^{\frac{\alpha}{R_\ast}}))\label{eq:derivativeAsym}.
\end{align}
Moreover, $\theta(\cdot,t)$ has a uniform $C^{2/R_\ast}$ bound for $0< t\leq T$ with the terminal profile understood at $t=T$. The profile $\theta_T$ has no H\"{o}lder bound at the origin with exponent $2/R_\ast<\gamma\leq1$; in particular, it is not Lipschitz there.
\end{theorem}
\begin{remark}
Theorem~\ref{thm:needle} excludes the needle-like singularity \eqref{Potential-Needle} recalled in Lemma~\ref{cusp-needle}, answering the cusp-versus-needle question in \cite[Remark~3]{[Hoang-Radosz]} for the stated data. Theorem \ref{thm:log} also gives a local stretching lower bound for every $p>R_\ast-1$: there exists $\delta_p>0$ such that
\begin{equation}\label{eq:localLower}
 \phi(x,t)\geq x^p
 \quad(0<x\leq\delta_p,\ 0\leq t\leq T).
\end{equation}
Indeed, by \eqref{eq:elasticlimit}, for any $\eta>0$ and sufficiently small $0<x\leq d<1$,
\begin{align*}
p_\ast-\eta\leq\frac{\log\phi_T(x)}{\log x}\leq p_\ast+\eta,
\end{align*}
or, equivalently,
\begin{align}\label{eq:powersandwich}
x^{p_\ast+\eta}\leq\phi_T(x)\leq x^{p_\ast-\eta}.
\end{align}
For $p>p_\ast$, take $\eta=p-p_\ast$ and use the  monotonicity of $\phi(x,t)$ in time to obtain $\phi(x,t)\geq\phi_T(x)\geq x^p$.
\end{remark}
\begin{remark}
The logarithmic limits in Theorem~\ref{thm:log} are weaker than the asymptotics in Theorem~\ref{thm:precise}.
The limit $\displaystyle\lim_{x\downarrow0}\frac{\log f(x)}{\log x}= p$ does not imply $\displaystyle\lim_{x\downarrow0}\frac{f(x)}{x^p}= \mathcal{A}\in(0,\infty)$.
For example, $f(x)=x^p\log\frac{e}{x}$ has logarithmic exponent $p$,  but its ratio to $x^p$ is unbounded.
This elementary example is not asserted to solve \eqref{HR}; it only distinguishes the two types of information.
In particular, \eqref{eq:logcusp} gives, as $y\downarrow0$,
\begin{align*}
\theta_0(0)-\theta_T(y)=y^{\frac{2}{R_\ast}+o(1)},
\end{align*}
which is less precise than \eqref{eq:thetaAsym}.
\end{remark}
\subsection{Main idea and proof outline}
Transport gives $\theta(\Phi(x,t),t)=\theta_0(x)$.
Two exact flow equations are
\begin{equation*}\label{eq:introflow}
 \phi_t(x,t)=\phi(x,t)\int_x^\infty \frac{\theta_0'(z)}{\Phi(z,t)}\,dz,\qquad \Phi_t(x,t)=\theta_0(x)-\theta_0(0)+\Phi(x,t)\int_x^\infty \frac{\theta'_0(z)}{\Phi(z,t)}\,dz.
\end{equation*}
The second follows by interchanging integrals; its inner integral is exactly $\Phi(z,t)$. This is where the particular kernel is essential.
The same reciprocal-position time integral occurs in
\begin{align*}
\frac{\phi_x(x,t)}{\phi(x,t)}
 =-\theta'_0(x)\int_0^t\frac{ds}{\Phi(x,s)},\qquad
 \log\frac{x\phi(x,t)}{\Phi(x,t)}
 =(\theta_0(0)-\theta_0(x))\int_0^t\frac{ds}{\Phi(x,s)}.
\end{align*}
Eliminating it gives
\begin{equation}\label{eq:introInvariant}
 \frac{\phi_x(x,t)}{\phi(x,t)}
 =\frac{-\theta'_0(x)}{\theta_0(0)-\theta_0(x)}\log\frac{x\phi(x,t)}{\Phi(x,t)}.
\end{equation}
We call this identity a first integral because it constrains the spatial shape at each time and eliminates the common time integral.
The dimensionless quantity $R(x,t):=\frac{x\Phi_x(x,t)}{\Phi(x,t)}$ records how the flow position changes under a change of label scale. An exact power map $\Phi=Cx^r$ has $R=r$, independent of $x$. Thus its logarithm $S=\log R$ is a natural variable for cusp geometry. By \eqref{eq:introInvariant}, $S$ satisfies
\begin{equation}\label{eq:introODE}
 xS_x=1-e^S+k(x)S.
\end{equation}
A scalar supersolution bounds $S$ from above. Integrating \eqref{eq:introInvariant} backwards from an outer label where $\phi=1$ then bounds $\phi$ from below. This turns control of relative growth into a noncollapse estimate. In one-dimensional transport, noncollapse is the geometric ingredient needed to recover a continuous scalar from the inverse flow.

At the terminal time, $k(x)\to2$ because the initial maximum is quadratic. On the logarithmic scale $s=\log x$, the limiting equation of \eqref{eq:introODE} is $S_s=1-e^S+2S$, with nonnegative equilibria  $0$ and $S_\ast$. The zero limit would force the stretching to remain positive at the origin, contradicting singularity formation. The selected value $S_\ast$ gives $\Phi_T(x)=x^{R_\ast+o(1)}$. Composing this geometry with the initial deficit,
\begin{align*}
\theta_0(0)-\theta_T(\Phi_T(x))=\theta_0(0)-\theta_0(x)=x^{2+o(1)},
\end{align*}
explains the exponent $2/R_\ast$. Universality refers to the exponent; the amplitude and singular time retain dependence on the initial profile.

There are two useful connections to broader singularity questions. First, bounded amplitude and growing derivatives can coexist with uniform fractional H\"older control. This is also a central theme in the nonlocal-drift analysis of Silvestre and Vicol \cite{[Silvestre-Vicol]}. The present estimate concerns classical solutions to \eqref{HR} up to $T$; it does not establish a corresponding estimate for the Hilbert-transform kernel or a continuation by weak solutions past $T$. Second, a terminal power shape differs from dynamical self-similarity. Our spatial ODE identifies the singular-time geometry, but does not prove convergence of an entire time-dependent rescaled solution to a self-similar profile.

Finally, the additional regularity in Theorem~\ref{thm:precise} plays a specific analytic role. It makes $k(x)-2=O(x^\alpha)$, which yields an integrable error in the logarithmic derivative of $\frac{\phi_T(x)}{x^{R_\ast-1}}$. An integrable error fixes a finite nonzero amplitude; an error that merely tends to zero need not do so. The proof therefore accounts both for the exponent and for the addtional hypothesis used to determine its coefficient.
\section{Preliminaries}\label{Preliminaries}
\subsection{Previous results}
For convenience, we recall the main result on the HR equation \eqref{HR} obtained by Hoang and Radosz \cite{[Hoang-Radosz]}.
\begin{lemma}\label{cusp-needle}
Assume \eqref{eq:data}.
Then there exist a finite time $T_s>0$ and constants $\nu\in(0,1)$ and $c>0$, depending on the initial data, such that $\theta\in C([0,T_s);C^2_c(\mathbb{R}_+))$, the limit
\begin{align*}
\theta(y,T_s)=\displaystyle\lim_{t\uparrow T_s}\theta(y,t)
\end{align*}
exists for all $y\in\mathbb{R}_+$,  and $\theta(\cdot,T_s)\in C^2(0,\infty)$.
Moreover,
\begin{align*}
\theta(y,T_s)\leq\theta_0(0)-c|y|^\nu
\end{align*}
near the origin. This permits either a cusp-like singularity or a needle-like discontinuity, the latter meaning
\begin{align}\label{Potential-Needle}
\displaystyle\lim_{y\rightarrow 0^+}\theta(y,T_s)<\theta_0(0).
\end{align}
\end{lemma}
\subsection{The stretching and flow map equations}\label{subsec:flow}
\textbf{2.2.1. Stretching equation.}
At any time before $T$, the velocity is sufficiently regular to define the classical flow map. Since the origin has zero velocity and starts at zero, uniqueness of the trajectory equation gives $\Phi(0,t)=0$. Differentiate the scalar along a trajectory, keeping its label $x$ fixed:
\begin{align*}
 \frac d{dt}\theta(\Phi(x,t),t)
 &=\theta_t(\Phi(x,t),t)
   +\theta_y(\Phi(x,t),t)\Phi_t(x,t)\\
 &=\bigl(\theta_t+u\theta_y\bigr)(\Phi(x,t),t)=0.
\end{align*}
Its value is therefore its value at time zero, namely $\theta_0(x)$. Differentiating this identity with respect to $x$ gives $\theta_y(\Phi(x,t),t)\Phi_x(x,t)=\theta'_0(x).$.
Thus
\begin{equation}\label{eq:transport}
 \theta(\Phi(x,t),t)=\theta_0(x),\qquad
 \theta_y(\Phi(x,t),t)=\frac{\theta'_0(x)}{\phi(x,t)}.
\end{equation}
Before $T$, positivity of $\phi$ makes $\Phi(\cdot,t)$ an increasing change of variables. In the velocity integral, first use a physical variable $w$, then substitute $w=\Phi(z,t)$.
Consequently,
\begin{eqnarray*}
\begin{split}
 u_y(\Phi(x,t),t)
 &=\int_{\Phi(x,t)}^\infty\frac{\theta_y(w,t)}{w}\,dw\\
 &=\int_x^\infty
   \frac{\theta'_0(z)}{\phi(z,t)\Phi(z,t)}\,\phi(z,t)\,dz
=\int_x^\infty\frac{\theta'_0(z)}{\Phi(z,t)}\,dz.
\end{split}
\end{eqnarray*}
Differentiating $\Phi_t(x,t)=u(\Phi(x,t),t)$ in $x$ then yields
\[
 \partial_t\Phi_x(x,t)=u_y(\Phi(x,t),t)\Phi_x(x,t)=\phi(x,t)\int_x^\infty\frac{\theta'_0(z)}{\Phi(z,t)}\,dz.
\]
Together with $\Phi(0,t)=0$, this gives
\begin{align}\label{eq:phieq}
\begin{cases}
 \phi_t(x,t)=\phi(x,t)\int_x^\infty\frac{\theta'_0(z)}{\Phi(z,t)}\,dz,~~~\Phi(x,t)=\int_0^x\phi(z,t)\,dz,\\
\phi(x,0)=1.
\end{cases}
\end{align}
At a fixed label, direct integration gives
\begin{equation*}
 \phi(x,t)=\exp\left(\int_0^t\int_x^\infty\frac{\theta'_0(z)}{\Phi(z,s)}\,dz\,ds\right).
\end{equation*}
Because $\theta'_0\leq0$, we have $0<\phi\leq1$ before $T$, and $\phi$ is nonincreasing in time at each label. Positivity at zero on a compact classical time interval is part of the flow theory.
From \eqref{eq:phieq},
\begin{align}\label{eq:log-stretching}
\partial_t\log\phi(x,t)=\int_x^\infty\frac{\theta'_0(z)}{\Phi(z,t)}\,dz,
\end{align}
and hence
\begin{equation}\label{eq:logphix}
 \partial_t\!\left(\frac{\phi_x}{\phi}\right)=-\frac{\theta'_0(x)}{\Phi(x,t)}.
\end{equation}
Initially $\phi_x=0$. Integrating in time gives
\begin{align}\label{ratio}
\frac{\phi_x(x,t)}{\phi(x,t)}
 =-\int_0^t\frac{\theta'_0(x)}{\Phi(x,s)}\,ds\geq0.
\end{align}
Since $\phi>0$, this proves $\phi_x\geq0$. In particular $\phi$ is nondecreasing in the label, while it is nonincreasing in time; the two monotonicities have different variables. The first makes $\Phi$ convex. For $0\leq z\leq x$, we have
$\varepsilon(t)\leq\phi(z,t)\leq\phi(x,t)\leq1$. Integrating in $z$ proves
\begin{equation}\label{eq:convex}
 \phi(x,t)\geq\varepsilon(t),\qquad
 \varepsilon(t)x\leq\Phi(x,t)\leq x\phi(x,t)\leq x.
\end{equation}
The mixed derivative used above is justified on every compact set of positive labels by differentiating the integral equation for $\phi$: its right-hand side is continuously differentiable in $x$. All divisions by $\Phi$ in these calculations take place at $x>0$. On a fixed compact time interval $[0,t_1]\subset[0,T)$, $\varepsilon$ has a positive minimum, and
\[
 0\leq\frac{-\theta'_0(z)}{\Phi(z,t)}
 \leq\frac1{\min_{[0,t_1]}\varepsilon}\frac{-\theta'_0(z)}z.
\]
The final function is bounded near zero because $-\theta'_0(z)=-\theta''_0(0)z+o(z)$, and vanishes beyond the support of $\theta'_0$. Thus $\int_0^\infty \frac{-\theta'_0(z)}{\Phi(z,t)}dz$ is finite, and the required continuous extensions at the origin are justified. No such time-uniform positive lower bound for $\varepsilon$ is assumed as $t\uparrow T$.

\textbf{2.2.2. An equation for the flow map.}
Integrate \eqref{eq:phieq} over $0<\sigma<x$ and interchange the integrals. The integration region is
$0\leq\sigma\leq x$, $z\geq\sigma$. For $0\leq z\leq x$, the inner $\sigma$-interval is $[0,z]$; for $z\geq x$, it is $[0,x]$. The integrands are nonnegative before the minus sign, so Tonelli's theorem permits the interchange. The basic equation for the flow position is
\begin{eqnarray}\label{eq:Phieq}
\begin{split}
\Phi_t(x,t)
 &=\int_0^x\phi(\sigma,t)\int_\sigma^\infty\frac{\theta'_0(z)}{\Phi(z,t)}\,dz\,d\sigma\\
 &=\int_0^x\frac{\theta'_0(z)}{\Phi(z,t)}\int_0^z\phi(\sigma,t)\,d\sigma\,dz
   +\int_x^\infty\frac{\theta'_0(z)}{\Phi(z,t)}\int_0^x\phi(\sigma,t)\,d\sigma\,dz\\
 &=\theta_0(x)-\theta_0(0)+\Phi(x,t)\int_x^\infty\frac{\theta'_0(z)}{\Phi(z,t)}\,dz.
\end{split}
\end{eqnarray}
Since $\Phi$ is increasing in the label,
\begin{eqnarray}\label{eq:speed}
\begin{split}
0 \leq\theta_0(0)-\theta_0(x)
&\leq-\Phi_t(x,t)\\
 &=\theta_0(0)-\theta_0(x)+\int_x^\infty (-\theta'_0(z))\frac{\Phi(x,t)}{\Phi(z,t)}\,dz\\
 &\leq \theta_0(0)-\theta_0(x)+\int_x^\infty(-\theta'_0(z)) \,dz=\theta_0(0).
\end{split}
\end{eqnarray}
This is the uniform speed bound.
\subsection{The first singular time and loss of $C^2$ regularity}
We use the local theory, including the existence theorem and positive-stretching continuation criterion for \eqref{HR}, established in \cite[Theorem~1 and Lemma~3]{[Hoang-Radosz]}. In canonical labels, a solution can be continued beyond a finite endpoint if its minimum stretching remains bounded below by a positive constant. The minimum equals $\varepsilon$ by \eqref{eq:convex}.
Here are the bounds behind this criterion in the present setting. Define
\begin{align}\label{eq:Btime}
H_0:=\sup_{x>0}\frac{|\theta'_0(x)|}x<\infty,\qquad
 B:=\int_0^\infty\frac{|\theta'_0(z)|}z\,dz<\infty.
\end{align}
If $\varepsilon(t)\geq\varepsilon_\ast>0$ on $[0,t_1)$, by \eqref{eq:convex} and \eqref{ratio}, then
\[
 0\leq\int_x^\infty\frac{|\theta'_0(z)|}{\Phi(z,t)}\,dz\leq \frac{B}{\varepsilon_\ast},\qquad
 0\leq\phi_x(x,t)
 \leq\phi(x,t)\frac{t\,|\theta'_0(x)|}{\varepsilon_\ast x}
 \leq \frac{t_1H_0}{\varepsilon_\ast}.
\]
Thus $\phi$, its first spatial derivative, and the integral denominators have the bounds required in the flow continuation argument. These estimates explain the criterion.
\begin{lemma}\label{singular-time}
Let $[0,T)$ be the maximal classical existence interval from \cite{[Hoang-Radosz]}. Then
$0<T<\infty$ and
\begin{align}\label{eq:epszero}
\lim_{t\uparrow T}\varepsilon(t)=0.
\end{align}
Moreover,
\begin{align*}
T\geq\Big(\int_0^\infty\frac{|\theta'_0(z)|}z\,dz\Big)^{-1}.
\end{align*}
\end{lemma}
\textbf{Proof.}
For $x\geq a$, the integral in \eqref{eq:phieq} vanishes, so $\phi(x,t)=1$. Equation \eqref{eq:Phieq} gives $\Phi_t(x,t)=-\theta_0(0)$ there, and hence
\begin{equation}\label{eq:tail}
 \Phi(x,t)=x-\theta_0(0)t\qquad(x\geq a).
\end{equation}
In particular, positivity of $\Phi(a,t)$ precludes existence for all $t\geq0$.

Since $\Phi(a,t)>0$ before $T$, the identity $\Phi(a,t)=a-\theta_0(0)t$ implies $t<\frac{a}{\theta_0(0)}$ throughout the classical interval.
Therefore $T\leq \frac{a}{\theta_0(0)}<\infty$. Monotonicity of $\varepsilon$ gives a nonnegative terminal limit. If that limit were positive, the continuation criterion would extend the solution beyond $T$, contradicting maximality. Consequently, \eqref{eq:epszero} holds.
By \eqref{eq:phieq} and  \eqref{eq:convex},
\begin{align*}
-\varepsilon'(t)=\varepsilon(t)\int_0^\infty\frac{|\theta'_0(z)|}{\Phi(z,t)}\,dz
 \leq\int_0^\infty\frac{|\theta'_0(z)|}z\,dz=B.
\end{align*}
Thus $\varepsilon(t)\geq1-Bt$. If $T<\frac1B$, the terminal stretching would remain positive, contradicting \eqref{eq:epszero}. Hence $T\geq\frac{1}{B}$.
\hfill\hfill$\square$\vskip12pt
\begin{corollary}
The scalar solution to \eqref{HR} loses its $C^2$ regularity at the singular time.
\end{corollary}
\textbf{Proof.}
Apply $\partial_y=\phi^{-1}\partial_x$ to the second identity in \eqref{eq:transport}:
\begin{equation*}\label{eq:secondDerivativeTransport}
 \theta_{yy}(\Phi(x,t),t)
 =\frac1{\phi(x,t)}\frac d{dx}\left(\frac{\theta'_0(x)}{\phi(x,t)}\right)
 =\frac{\theta''_0(x)\phi(x,t)-\theta'_0(x)\phi_x(x,t)}{\phi(x,t)^3}.
\end{equation*}
At $x=0$, using $\theta'_0(0)=0$, $\phi(0,t)=\varepsilon(t)$ and \eqref{eq:epszero}, we obtain
\begin{equation*}\label{eq:curvatureblowup}
 \theta_{yy}(0,t)=\frac{\theta''_0(0)}{\varepsilon(t)^2}\rightarrow-\infty,~~~(t\uparrow T).
\end{equation*}
This proves loss of classical $C^2$ regularity.
\hfill\hfill$\square$\vskip12pt
In contrast, transport preserves the bound $0\leq\theta\leq \theta_0(0)$ and the value at the origin. The remaining problem is therefore the shape of a bounded scalar at the singular time, rather than blow-up of the scalar amplitude.
\section{Uniform lower bound and needle exclusion}
\subsection{The first integral and the logarithmic elasticity}
\begin{lemma}\label{First-integral}
For every $x>0$ and $0<t<T$,
\begin{align}\label{eq:firstIntegral}
\frac{\phi_x(x,t)}{\phi(x,t)}=\frac{-\theta'_0(x)}{\theta_0(0)-\theta_0(x)}
 \log\frac{x\phi(x,t)}{\Phi(x,t)}.
\end{align}
\end{lemma}
\textbf{Proof.}
Integrating \eqref{eq:logphix} gives
\begin{equation}\label{eq:identity1}
 \frac{\phi_x(x,t)}{\phi(x,t)}=-\theta'_0(x)\int_0^t\frac{ds}{\Phi(x,s)}.
\end{equation}
For a fixed positive label, $\Phi(x,s)$ has a positive lower bound on $[0,t]$, so this time integral is finite.
Next, by \eqref{eq:phieq} and \eqref{eq:Phieq}, we derive that
\begin{eqnarray}\label{eq:elasticTime}
\begin{split}
\partial_t\left(\log\frac{x\phi(x,t)}{\Phi(x,t)}\right)
 &=\int_x^\infty\frac{\theta'_0(z)}{\Phi(z,t)}\,dz-\left(\frac{\theta_0(x)-\theta_0(0)}{\Phi(x,t)}+\int_x^\infty\frac{\theta'_0(z)}{\Phi(z,t)}\,dz\right)\\
 &=\frac{\theta_0(0)-\theta_0(x)}{\Phi(x,t)}.
\end{split}
\end{eqnarray}
The initial logarithm vanishes, while the initial deficit $\theta_0(0)-\theta_0(x)$ is independent of time. Thus
\begin{equation}\label{eq:identity2}
 \log\frac{x\phi(x,t)}{\Phi(x,t)}=(\theta_0(0)-\theta_0(x))\int_0^t\frac{ds}{\Phi(x,s)}.
\end{equation}
For $x>0$, $\theta_0(0)>\theta_0(x)$. We may therefore divide \eqref{eq:identity2} by  $\theta_0(0)-\theta_0(x)$ and substitute the result into \eqref{eq:identity1}. This yields the exact first integral \eqref{eq:firstIntegral}.
\hfill\hfill$\square$\vskip12pt
Consequently, the logarithmic elasticity $S=S(x,t)$ defined by \eqref{eq:Sdef} satisfies a spatial ODE.
\begin{lemma}\label{lemma:Spatial-ODE}
For $x>0$ and $0<t<T$,
\begin{equation}\label{eq:spatialODE}
\quad x S_x=1-e^S+\frac{x(-\theta'_0(x))}{\theta_0(0)-\theta_0(x)}S.
\end{equation}
At each fixed $t<T$,
\begin{equation}\label{eq:Sboundary}
 \lim_{x\downarrow0}S(x,t)=0.
\end{equation}
\end{lemma}
\textbf{Proof.}
Differentiate in $x$ and use \eqref{eq:firstIntegral}:
\begin{align*}
 S_x&=\frac1x+\frac{\phi_x}{\phi}-\frac{\Phi_x}{\Phi}
 =\frac{1-e^S}{x}+\frac{-\theta'_0(x)}{\theta_0(0)-\theta_0(x)}S.
\end{align*}
This proves \eqref{eq:spatialODE}.
The continuity of $\phi$ at the origin gives
\begin{align*}
\lim_{x\downarrow0}\frac{\Phi(x,t)}x
=\lim_{x\downarrow0}\frac1x\int_0^x\phi(z,t)\,dz=\varepsilon(t),
 \qquad\lim_{x\downarrow0} \phi(x,t)=\varepsilon(t)>0.
\end{align*}
The numerator and denominator in $R=\phi/(\Phi/x)$ have the same positive limit. Hence $\displaystyle\lim_{x\downarrow0}R(x,t)=1$ and \eqref{eq:Sboundary} follows.
\hfill\hfill$\square$\vskip12pt

\begin{remark}
There is no explicit time variable on the right-hand side of \eqref{eq:spatialODE}:  time selects a member of a family of  spatial solutions.
Since the equation involves division by $x$, the endpoint $x=0$ is singular.
The condition $S\to0$ there is not an ordinary initial condition at a positive label, and does not force $S$ to vanish identically.
In contrast, \eqref{eq:elasticTime} gives
\begin{align*}
 S_t(x,t)=\frac{\theta_0(0)-\theta_0(x)}{\Phi(x,t)}>0\qquad(x>0).
\end{align*}
Thus the elasticity grows with time even though the stretching itself decreases. Both observations enter the terminal argument.
\end{remark}
\subsection{A uniform barrier}\label{subsec:uniform-barrier}
\begin{lemma}\label{Unifrom-barrier}
For every $x>0$ and $0<t<T$,
\begin{equation}\label{eq:uniformS}
 0\leq S(x,t)\leq S_K.
\end{equation}
\end{lemma}
\textbf{Proof.}
By \eqref{eq:convex}, $\Phi(x,t)\leq x\phi(x,t)$ , so $R(x,t)\geq1$ and $S(x,t)\geq0$.
For $t<T$ and write $w(x)=S(x,t)-S_K$. Since $1-e^{S_K}+KS_K=0$, \eqref{eq:spatialODE} gives
\begin{align}\label{eq:wequation}
 w'(x)=c_t(x)w(x)+\frac{k(x)-K}{x}S_K,
\end{align}
where
\begin{align*}
 c_t(x)=\frac1x\Big[k(x)-\int_0^1 e^{S_K+v(S(x,t)-S_K)}dv\Big].
\end{align*}
The integral is the divided difference of the exponential, written so that the formula also makes sense when $w=0$.
For a fixed $t<T$, \eqref{eq:Sboundary} allows us to choose $0<d<x$ sufficiently small that $w(d)<0$, fix an $L>x$.
All coefficients in \eqref{eq:wequation} are bounded on $[d,L]$ at this fixed time.

by \eqref{eq:Sboundary}, we may choose $0<d<x$ sufficiently small such that $w(d)<0$, and fix an $L>x$.
All coefficients in \eqref{eq:wequation} are bounded on $[d,L]$ at this fixed time. Since the forcing is nonpositive, integration yields
\begin{align*}
w(x)\leq w(d)e^{\int_d^x c_t(z)dz}<0.
\end{align*}
 Thus $S$ cannot cross the constant barrier, proving \eqref{eq:uniformS}.
\hfill\hfill$\square$\vskip12pt
\subsection{Proof of Theorem \ref{thm:needle}}\label{subsec:terminal}
\textbf{Proof of Theorem \ref{thm:needle}.}
We divide the proof into three steps.

\textbf{Step 1. The lower bounds.}
The barrier controls the logarithmic spatial derivative of the stretching.
We now turn it into a bound for the stretching itself.
By \eqref{eq:phieq}, $\phi(a,t)=1$ at every time.
For any $0< x\leq a$ and $0\leq t<T$, direct integration oF \eqref{eq:firstIntegral} and Lemma \ref{Unifrom-barrier} gives
\begin{align*}
 -\log\phi(x,t)
 &=\int_x^a\frac{-\theta'_0(z)}{\theta_0(0)-\theta_0(z)}\log\frac{z\phi(z,t)}{\Phi(z,t)}\,dz\notag\\
 &\leq S_K\int_x^a\frac{-\theta'_0(z)}{\theta_0(0)-\theta_0(z)}\,dz=S_K\log\frac {\theta_0(0)}{\theta_0(0)-\theta_0(x)}.
\end{align*}
This proves the first bound in \eqref{eq:globalLower}.
Using
\begin{align*}
\frac{-\theta'_0(x)}{\theta_0(0)-\theta_0(x)}=\frac{k(x)}{x}\leq \frac{K}{x},
\end{align*}
and \eqref{eq:RK}, we also get
\begin{equation*}
 -\log\phi(x,t)\leq KS_K\log\frac{a}{x}=(R_K-1)\log\frac{a}{x},
\end{equation*}
which is exactly the second bound. Both extend to $x=0$, where the right-hand sides vanish, and to $t=0$.

For a direct power bound near zero, \eqref{eq:quadratic} gives
\begin{align*}
\theta_0(0)-\theta_0(x)\geq -\frac{1}{4}\theta''_0(0)x^2
\end{align*}
on some $(0,d]$. Therefore, by the first inequality in \eqref{eq:globalLower},
\begin{align*}
\phi(x,t)\geq
 \left(-\frac14\frac{\theta''_0(0)}{\theta_0(0)}\right)^{S_K}x^{2S_K}
 \qquad(0<x\leq d,\ t<T).
\end{align*}
\textbf{Step 2. Limits of the flow and stretching.}
Since $\phi$ decreases in time and is nonnegative, the limit
\begin{align}\label{eq:phi-pointwise-limit}
\phi_T(x)=\lim_{t\uparrow T}\phi(x,t)
\end{align}
exists. The time-independent lower bounds in \eqref{eq:globalLower} imply $\phi_T(x)>0$ for $x>0$, whereas \eqref{eq:epszero} gives $\phi_T(0)=0$.
On any $[0,L]$, dominated convergence with $0\leq\phi\leq1$ gives
\begin{equation}\label{eq:PhiTerminalIntegral}
 \Phi_T(x)=\int_0^x\phi_T(z)\,dz.
\end{equation}
Alternatively, the speed bound \eqref{eq:speed} directly shows  that $\Phi(x,t)$ is Cauchy as $t\uparrow T$: for $t<s<T$,
\begin{align*}
0\leq\Phi(x,t)-\Phi(x,s)\leq \theta_0(0)(s-t).
\end{align*}
Letting $s\uparrow T$ yields the uniform estimate
\begin{equation}\label{eq:PhiConvergence}
 0\leq\Phi(x,t)-\Phi_T(x)\leq \theta_0(0)(T-t).
\end{equation}
The terminal position is continuous because it is the integral of a locally bounded function. More explicitly, $0\leq\phi_T\leq1$ gives
$$|\Phi_T(x_2)-\Phi_T(x_1)|\leq|x_2-x_1|.$$
It is strictly increasing: for $0<x_1<x_2\leq a$, the second lower bound in \eqref{eq:globalLower} implies
\[
 \Phi_T(x_2)-\Phi_T(x_1)
 \geq
 \frac{a}{R_K}\Big[\Big(\frac{x_2}{a}\Big)^{R_K}-\Big(\frac{x_1}{a}\Big)^{R_K}\Big]>0.
\]
The same reasoning includes $x_1=0$, and beyond $a$ the derivative is $1$.
Also $\Phi_T(0)=0$ and, by the terminal version of \eqref{eq:tail},
\begin{align*}
\Phi_T(x)=x-\theta_0(0)T~~~(x\geq a).
\end{align*}
A continuous strictly increasing map with these endpoint values is a bijection of $[0,\infty)$ onto itself, and its inverse is continuous.
In particular, no positive label maps to zero.

To justify the differentiability of the limit,
fix $[d,L]\subset(0,\infty)$. Since $\Phi(\cdot,t)\geq\Phi_T$,
\[
 \Phi(x,t)\geq\Phi_T(d)>0,\qquad
\int_x^\infty\frac{|\theta'_0(z)|}{\Phi(z,t)}\,dz\leq \frac{\theta_0(0)}{\Phi_T(d)},\qquad |\phi_t(x,t)|\leq \frac{\theta_0(0)}{\Phi_T(d)}
\]
for $x\geq d$. Hence $\phi(\cdot,t)$ is uniformly Cauchy in the supremum norm on $[d,L]$ as $t\uparrow T$, and its limit $\phi_T$ is continuous.
Lemma \ref{First-integral} gives
\begin{equation*}
 \phi_x(x,t)=\frac{-\theta'_0(x)}{\theta_0(0)-\theta_0(x)}\phi(x,t)
 \log\frac{x\phi(x,t)}{\Phi(x,t)}.
\end{equation*}
This proves the uniform convergence of $\phi_x$ on $[d,L]$: the factor $\frac{-\theta'_0(x)}{\theta_0(0)-\theta_0(x)}$ is continuous there, while $\phi$ and $\Phi$ converge uniformly and stay strictly positive on this compact interval. Consequently, the argument of the logarithm stays in a compact subset of $(0,\infty)$  and also converges uniformly.

To verify that the limit of the derivatives is the derivative of the limit, let $q$ denote this uniform limit of $\phi_x$.
Letting $t\uparrow T$ in
\begin{align*}
 \phi(x,t)-\phi(d,t)=\int_d^x\phi_x(z,t)\,dz
\end{align*}
yields that
\begin{align*}
\phi_T(x)-\phi_T(d)=\int_d^x q(z)\,dz.
\end{align*}
Since $q$ is continuous, $\phi_T'=q$. This proves $\phi_T\in C^1((0,\infty))$ and $\Phi_T\in C^2((0,\infty))$.
At $y=\Phi_T(x)>0$,
\begin{align*}
(\Phi_T^{-1})'(y)=\frac{1}{\phi_T(x)},~~~(\Phi_T^{-1})''(y)=-\frac{\phi_T'(x)}{\phi_T(x)^3}.
\end{align*}
Both are continuous away from the origin, proving the desired inverse regularity.

\textbf{Step 3. Continuity of the terminal scalar.}
Fix $y>0$ and put $x=\Phi_T^{-1}(y)>0$. If $0<d<x$, strict monotonicity gives
\[
 \Phi_T(x-d)<y<\Phi_T(x+d).
\]
By the uniform convergence in \eqref{eq:PhiConvergence}, the same inequalities hold with $\Phi(\cdot,t)$ in place of $\Phi_T$ for $t$ close enough to $T$.
Taking  inverses gives
$x-d<\Phi^{-1}(y,t)<x+d$.
As $d$ is arbitrary, the inverse labels converge to $x$.
For $y=0$ they equal zero at every time. Transport and continuity of $\theta_0$ yield
\begin{equation}\label{eq:convergence-solution-terminal}
 \theta(y,t)\longrightarrow \theta_0(\Phi_T^{-1}(y))=\theta_T(y)~~~(t\uparrow T).
\end{equation}
The composition is continuous on the half-line and is $C^2$ away from the origin.

Continuity at the origin can also be checked directly.
Given a small label $d>0$,
$0<y<\Phi_T(d)$ implies $0<\Phi_T^{-1}(y)<d$, whence
\begin{align*}
0\leq \theta_0(0)-\theta_T(y)
 \leq \theta_0(0)-\theta_0(d).
\end{align*}
Letting $d\downarrow0$ gives
\begin{align*}
\lim_{y\downarrow0}\theta_T(y)=\theta_0(0).
\end{align*}

For completeness, the convergence in \eqref{eq:convergence-solution-terminal} is uniform in physical space as well. By \eqref{eq:Phieq}, the velocity along a particle is
\begin{align*}
u(\Phi(x,t),t)=\theta_0(x)-\theta_0(0)+\Phi(x,t)\int_x^\infty\frac{\theta'_0(z)}{\Phi(z,t)}\,dz\leq0.
\end{align*}
Also, \eqref{eq:transport} gives $\theta_y=\theta'_0/\phi\leq0$. Their product is nonnegative, so
$\theta_t=-u\theta_y\leq0$ at each physical position. The scalar support is transported to the left; it is contained in $[0,a]$ at every time.
Here is a short version of the compactness argument usually called Dini's theorem. Choose $t_n\uparrow T$ and set $f_n(y)=\theta(y,t_n)$. On $[0,a]$, the continuous functions $f_n$ decrease to the continuous function $\theta_T$. For a given $\eta>0$, the relatively open sets
\[
 U_n=\{y\in[0,a]:f_n(y)-\theta_T(y)<\eta\}
\]
increase with $n$ and cover $[0,a]$ by pointwise convergence. Compactness gives a finite subcover. Since the sets are nested, one of them, say $U_N$, already covers the whole interval. Thus $\sup_{[0,a]}|f_N-\theta_T|<\eta$, and the same holds for every $n\geq N$. For arbitrary $t\geq t_N$, monotonicity gives that
\begin{align*}
0\leq\theta(y,t)-\theta_T(y)\leq f_N(y)-\theta_T(y).
\end{align*}
Outside $[0,a]$ all functions vanish. This proves uniform convergence.
\hfill\hfill$\square$\vskip12pt
\begin{remark}
Local uniform convergence of $\phi$, $\phi_x$, and $\Phi$ permits passage to the limit in $S$ and its spatial derivative. Hence
\begin{equation}\label{eq:ST}
 S_T(x)=\log\frac{x\phi_T(x)}{\Phi_T(x)},\qquad
 0<S_T(x)\leq S_K,\qquad
 x S_T'(x)=1-e^{S_T(x)}+k(x)S_T(x).
\end{equation}
For strict positivity, fix $t_0\in(0,T)$. At each $x>0$, the identity \eqref{eq:identity2} gives
\begin{align*}
S(x,t_0)=(\theta_0(0)-\theta_0(x))\int_0^{t_0}\frac{ds}{\Phi(x,s)}>0.
\end{align*}
Since $S_t>0$, its terminal limit is at least this positive number. All denominators and logarithms in \eqref{eq:ST} are legitimate at positive labels.
Behavior at the singular endpoint must be analyzed by a limit, rather than by substituting $x=0$.
\end{remark}
\section{Universal terminal logarithmic exponent}
\subsection{An elementary phase-line lemma}
Set $s=\log x$, so $x=e^s$ and $x\frac{d}{dx}=\frac{d}{ds}$. The limit $x\downarrow0$  corresponds to $s\to-\infty$. The terminal equation \eqref{eq:spatialODE} becomes an ODE on $(-\infty,s_0]$ with coefficient $k(e^s)\to2$. The limiting right-hand side is
\begin{equation*}\label{eq:fstar}
 f_2(S)=1-e^S+2S.
\end{equation*}
The concavity calculation in Subsection~\ref{sucsec:Assumptions and notation}, with $K=2$, shows that it has exactly two nonnegative zeros, $0$ and $S_\ast$. Its sign pattern is
\[
 \begin{array}{c|cccc}
 S&0&(0,S_\ast)&S_\ast&(S_\ast,\infty)\\ \hline
 f_2(S)&0&+&0&-
 \end{array}
\]
For increasing $s$, the positive arrows between the roots point toward $S_\ast$, and the negative arrows above it also point toward $S_\ast$. Our limit concerns the opposite direction, $s\to-\infty$. The next lemma explains rigorously why boundedness still leaves only the two roots as possible past limits, even when the coefficient is not exactly constant.
\begin{lemma}\label{lem:phase}
Let $q$ be continuous with $q(s)\to2$ as $s\to-\infty$. If a positive bounded $C^1$ function $Z$ on $(-\infty,s_0]$ solves
\begin{equation*}\label{eq:phaseLemma}
 Z'=1-e^Z+q(s)Z,
\end{equation*}
then $Z(s)\to0$ or $Z(s)\to S_\ast$ as $s\to-\infty$.
\end{lemma}
\textbf{Proof.}
Write $F(s,z)=1-e^z+q(s)z$ and choose $H>\sup Z$. For $0<d<S_\ast/2$, the limiting function $f_2$ has a strictly positive minimum on $[d,S_\ast-d]$ and a strictly negative maximum on $[S_\ast+d,H]$, whenever the latter interval is nonempty. Since
\begin{align*}
|F(s,z)-f_2(z)|=|q(s)-2|z\leq H|q(s)-2|,
\end{align*}
the convergence is uniform for $0\leq z\leq H$. Thus there exist $s_d$ and $c_d>0$ such that, for $s\leq s_d$,
\begin{equation}\label{eq:phaseSigns}
 F(s,z)\geq c_d\quad(d\leq z\leq S_\ast-d),\qquad
 F(s,z)\leq-c_d\quad(S_\ast+d\leq z\leq H).
\end{equation}

\textbf{Step 1. Values above the upper root in the distant past.}
Suppose $Z(s_1)\geq S_\ast+d$ at some $s_1\leq s_d$. Following the solution backwards, it cannot leave this region through its lower boundary: at the boundary its forward derivative is negative, so its backwards direction points upward. While it remains in the region, $Z'\leq-c_d$. Consequently, for $s<s_1$,
\[
 Z(s)\geq Z(s_1)+c_d(s_1-s).
\]
This contradicts boundedness as $s\to-\infty$. Hence $Z(s)<S_\ast+d$ for all sufficiently negative $s$. Since $d$ is arbitrary, $\displaystyle\limsup_{s\to-\infty}Z(s)\leq S_\ast$.

\textbf{Step 2. Distinguishing the two roots.}
For sufficiently negative time, the vector field is positive at $S_\ast/2$. The region $Z\leq S_\ast/2$ is therefore invariant backwards: a backwards trajectory cannot cross its boundary upwards.

If $Z(s_1)\leq S_\ast/2$ at one such time, then $Z(s)\leq S_\ast/2$ for all $s\leq s_1$. Fix $0<d<S_\ast/2$ and put $r=\min\{s_1,s_d\}$, so \eqref{eq:phaseSigns} holds throughout $(-\infty,r]$. If the solution never went below $d$ there, it would stay in $[d,S_\ast/2]$, where $Z'\geq c_d$. Backwards integration would give
$$Z(s)\leq Z(r)-c_d(r-s)$$
and eventually violate positivity. It must therefore go below $d$. Positivity of the vector field at $d$ prevents a backwards return above $d$. For every $d>0$ it is eventually below $d$, so $Z(s)\to0$.

Otherwise $Z(s)>S_\ast/2$ for all sufficiently early times. Fix $0<d<S_\ast/2$. If $Z$ were at or below $S_\ast-d$ at an early enough time, that region would be invariant backwards at its upper boundary, because the vector field there is positive. It would then stay in $[S_\ast/2,S_\ast-d]$ for all earlier times. The lower bound $Z'\geq c_d$ would again force it below $S_\ast/2$ in finite backwards time, a contradiction. Hence $Z>S_\ast-d$ for all sufficiently early times. Together with \textbf{Step 1}, this gives $Z(s)\to S_\ast$.
\hfill\hfill$\square$\vskip12pt
\subsection{Proof of Theorem \ref{thm:log}}
\textbf{Proof of Theorem \ref{thm:log}.}
We divide the proof into two steps.

\textbf{Step 1. Zero limit incompatible with singularity.}
Apply Lemma~\ref{lem:phase} with $Z(s)=S_T(e^s)$ and $q(s)=k(e^s)$. Suppose $\displaystyle\lim_{x\downarrow0}S_T(x)=0$. Since $\displaystyle\lim_{x\downarrow0}k(x)=2$,  \eqref{eq:ST} gives, for sufficiently small $x$,
\begin{equation}\label{eq:smallS}
 xS_T'(x)\geq\tfrac12 S_T(x).
\end{equation}
 Indeed,  $\frac{e^S-1}{S}\to1$ as $S\downarrow0$. Choose $d>0$ so small that $k(x)\geq\frac74$ and $\frac{e^{S_T(x)}-1}{S_T(x)}\leq\frac54$ on $(0,d]$. The right side of \eqref{eq:ST} is then at least $\tfrac12S_T$.
Divide \eqref{eq:smallS} by $xS_T(x)>0$ and integrate from $x$ to $d$:
\begin{align*}
 \log S_T(d)-\log S_T(x)
 \geq
 \frac12\log\frac dx.
\end{align*}
It follows that
\begin{equation*}
 0<S_T(x)\leq S_T(d)\Big(\frac xd\Big)^{1/2}\qquad(0<x\leq d).
\end{equation*}
The terminal first integral therefore implies that
\begin{equation*}\label{eq:integrableLogDerivative}
 0\leq\frac{\phi_T'(x)}{\phi_T(x)}
 =\frac{k(x)}x S_T(x)\leq \frac{C}{\sqrt{x}}.
\end{equation*}
This bound is integrable at the origin, so
\[
 \log\phi_T(d)-\log\phi_T(x)
 \leq C\int_x^d \frac{\,dz}{\sqrt{z}}
 \leq2C\sqrt d,~~~~~~\phi_T(x)\geq c_0:=\frac{\phi_T(d)}{e^{2C\sqrt d}}>0
\]
for every $0<x\leq d$.
For a fixed $t<T$, monotonicity in time gives $\phi(x,t)\geq\phi_T(x)\geq c_0$.
Letting $x\downarrow0$, using continuity of the preterminal stretching at zero.  Then $\varepsilon(t)\geq c_0$, independently of $t$, contradicting \eqref{eq:epszero}. Thus  Lemma \ref{lem:phase} leaves only
\begin{equation}\label{eq:Slimit}
 \lim_{x\downarrow0}S_T(x)=S_\ast.
\end{equation}
\textbf{Step 2. Logarithmic exponents.}
\eqref{eq:phi-pointwise-limit} and \eqref{eq:epszero} gives $\phi_T(0)=0$.
Then, by l'H\^{o}pital's rule,  the terminal first integral \eqref{eq:firstIntegral} and \eqref{eq:Slimit},  we derive that
\begin{equation}\label{eq:philogDerivative}
\lim_{x\downarrow0}\frac{\log\phi_T(x)}{\log x}
=\lim_{x\downarrow0}\frac{x\phi_T'(x)}{\phi_T(x)}=\lim_{x\downarrow0}k(x)S_T(x)=2S_\ast=R_\ast-1.
\end{equation}
This is \eqref{eq:elasticlimit}.
Similarly, $\Phi_T(0)=0$ and
\begin{equation*}
\lim_{x\downarrow0}\frac{\log\Phi_T(x)}{\log x}=\lim_{x\downarrow0}\frac{x\phi_T(x)}{\Phi_T(x)}=\lim_{x\downarrow0}e^{S_T(x)}=R_\ast,
\end{equation*}
which proves \eqref{eq:PhiLog}.
To pass to physical space, we set $y=\Phi_T(x)$. The terminal map is a homeomorphism with $\Phi_T(0)=0$, so $x\downarrow0$ exactly when $y\downarrow0$. Again by l'H\^{o}pital's rule and \eqref{eq:quadratic}, we have that
\begin{align*}
\lim_{x\downarrow0}\frac{\log (\theta_0(0)-\theta_0(x))}{\log x}=\lim_{x\downarrow0}\frac{-x\theta'_0(x)}{\theta_0(0)-\theta_0(x)}=2.
\end{align*}
Transport structure gives $\theta_T(y)=\theta_0(x)$, and hence
\begin{equation*}
\lim_{y\downarrow0} \frac{\log(\theta_0(0)-\theta_T(y))}{\log y}
 =\lim_{x\downarrow0}\frac{\frac{\log (\theta_0(0)-\theta_0(x))}{\log x}}{\frac{\log\Phi_T(x)}{\log x}}
 =\frac2{R_\ast},
\end{equation*}
which is exactly \eqref{eq:logcusp}.
For the derivative, \eqref{eq:quadratic} and \eqref{eq:philogDerivative} yield
\begin{align*}
\lim_{x\downarrow0}\frac{\log \frac{-\theta'_0(x)}{\phi_T(x)}}{\log x}
&=\lim_{x\downarrow0}\frac{\log(-\theta'_0(x))}{\log x}-\lim_{x\downarrow0}\frac{\log\phi_T(x)}{\log x}\\
&=\lim_{x\downarrow0}\frac{x\theta''_0(x)}{\theta'_0(x)}-(R_\ast-1)
=2-R_\ast.
\end{align*}
The derivative is strictly negative near zero by the initial Taylor expansion and positive stretching. Hence all logarithms are defined there, and
\begin{align*}
\lim_{y\downarrow0}
 \frac{\log\bigl(-\partial_y\theta_T(y)\bigr)}{\log y}
 =\lim_{x\downarrow0}\frac{\frac{\log \frac{-\theta'_0(x)}{\phi_T(x)}}{\log x}}{\frac{\log\Phi_T(x)}{\log x}}
 =\frac{2}{R_\ast}-1.\label{eq:logcusp-derivative}
\end{align*}
This proves \eqref{eq:logcusp-derivative}.
\hfill\hfill$\square$\vskip12pt
\section{A precise cusp and uniform H\"{o}lder bounds}
\subsection{Quantitative convergence of the elasticity}
\begin{lemma}\label{lem:Quantitative-convergence}
If assume in addition that $|\theta''_0(x)-\theta''_0(0)|\leq Cx^\alpha$ near the origin for some $\alpha\in(0,1]$. Then
\begin{equation*}
 S_T(x)=S_\ast+O(x^\alpha)~~~(x\downarrow0).
\end{equation*}
\end{lemma}
\textbf{Proof.} Assume the stated bound holds for $0\leq x\leq\delta$.
Then, integration and $\theta'_0(0)=0$ give that, for any $0\leq x\leq\delta$,
\begin{align*}
|\theta'_0(x)-\theta''_0(0)x|
\leq\int_0^x|\theta''_0(z)-\theta''_0(0)|\,dz
\leq
\frac C{1+\alpha}x^{1+\alpha}.
\end{align*}
A second integration yields that, for any $0\leq x\leq\delta$,
\begin{align*}
\Big|(\theta_0(0)-\theta_0(x))+\frac 12
 \theta''_0(0)x^2\Big|
 &\leq\int_0^x|\theta'_0(z)-\theta''_0(0)z|\,dz\\
 &\leq\frac C{(1+\alpha)(2+\alpha)}x^{2+\alpha}.
\end{align*}
Consequently, for small $x$,
\begin{align}\label{eq:Taylor}
\theta'_0(x)=\theta''_0(0)x+O(x^{1+\alpha}),\quad
 \theta_0(0)-\theta_0(x)=-\frac 12\theta''_0(0)x^2+O(x^{2+\alpha}),
\end{align}
and thus
\begin{eqnarray}\label{eq:HolderData}
\begin{split}
k(x)=\frac{-x(\theta''_0(0)x+O(x^{1+\alpha}))}{-\frac 12\theta''_0(0)x^2+O(x^{2+\alpha})}=2+O(x^\alpha)~~~(x\downarrow0).
\end{split}
\end{eqnarray}
We now turn this coefficient error into a rate for $S_T$.
Write $s=\log x$ and $z(s)=S_T(e^s)-S_\ast$.
By \eqref{eq:Slimit}, $\displaystyle\lim_{s\rightarrow-\infty}z(s)=0$.
The terminal ODE in \eqref{eq:ST} gives
\[
 \frac{d}{ds}S_T(e^s)
 =f_2(S_T(e^s))+\bigl(k(e^s)-2\bigr)S_T(e^s).
\]
Since $f_2(S_\ast+z)
 =-(e^{S_\ast+z}-e^{S_\ast})+2z$,   the exact equation is
\begin{equation}\label{eq:zlinear}
 z'(s)+c(s)z(s)=(k(e^s)-2)S_T(e^s),
\end{equation}
where
\begin{equation*}
 c(s)=\begin{cases}
 \displaystyle\frac{e^{S_\ast+z(s)}-e^{S_\ast}}{z(s)}-2,&z(s)\ne0,\\[6pt]
 R_\ast-2,&z(s)=0.
 \end{cases}
\end{equation*}
The divided difference equals
$\int_0^1e^{S_\ast+vz(s)}\,dv$, so its apparent singularity is removable. Thus
\begin{align*}
\lim_{s\rightarrow-\infty}c(s)=R_\ast-2>0.
\end{align*}
Choose $s_0<0$ so that
\begin{align*}
c(s)\geq\frac{R_\ast}{2}-1>0~~~~~ (s\leq s_0).
\end{align*}
For fixed $s\leq s_0$ and any $L<s$, variation of constants in \eqref{eq:zlinear} yields that
\begin{align}\label{ODE:solution}
 z(s)={}&e^{-\int_L^s c(v)\,dv}z(L)+\int_L^s e^{-\int_\sigma^s c(v)\,dv}
 \bigl(k(e^\sigma)-2\bigr)S_T(e^\sigma)\,d\sigma.
\end{align}
The first term is bounded by
\begin{align*}
|z(L)|e^{-(\frac{R_\ast}{2}-1)(s-L)}\to0,~{\rm  as}~ L\to-\infty,
\end{align*}
By \eqref{eq:HolderData} and Lemma \ref{Unifrom-barrier}, the remaining term has absolute value at most
\begin{align*}
CS_K\int_{-\infty}^s e^{-(\frac{R_\ast}{2}-1)(s-\sigma)}e^{\alpha\sigma}\,d\sigma
=\frac{CS_K}{\alpha+\frac{R_\ast}{2}-1}e^{\alpha s}.
\end{align*}
Therefore $S_T(x)=S_\ast+O(x^\alpha)~~~(x\downarrow0)$.
\hfill\hfill$\square$\vskip12pt
\subsection{Uniform H\"{o}lder bound}
Stretching is measured in label space, whereas H\"older continuity is measured in physical space. The following estimate carries the bound from one coordinate system to the other. It also uses the quadratic nature of the initial deficit through $-\theta'_0(x)\leq H_0x$.
\begin{lemma}\label{lem:holder}
Suppose
$\phi(x,t)\geq cx^p$
on $0<x\leq a$, uniformly in time, for some $p>1$ and $c>0$. Then the scalar profile $\theta$ has uniformly bounded $C^{\frac{2}{p+1}}$ seminorms on $[0,\infty)$.
\end{lemma}
\textbf{Proof.}
Let $0\leq x_1<x_2\leq a$ and $y_i=\Phi(x_i,t)$, $i=1,2$. Then
\begin{align}
 y_2-y_1&=\int_{x_1}^{x_2}\phi(z,t)\,dz
 \geq\frac {c}{p+1}(x_2^{p+1}-x_1^{p+1}),\label{eq:HolderStep1}\\
 |\theta(y_2,t)-\theta(y_1,t)|
 &=\theta_0(x_1)-\theta_0(x_2)
 \leq\frac {H_0}{2}(x_2^2-x_1^2).\label{eq:HolderStep2}
\end{align}
For $0<r<1$ and $v,w\geq0$, $(v+w)^r\leq v^r+w^r$. With $r=\frac{2}{p+1}$, this implies
\begin{align*}
x_2^2-x_1^2
&=(x_2^{p+1})^{\frac{2}{p+1}}-(x_1^{p+1})^{\frac{2}{p+1}}\\
&\leq(x_2^{p+1}-x_1^{p+1})^{\frac{2}{p+1}},
\end{align*}
which along with \eqref{eq:HolderStep1} and \eqref{eq:HolderStep2} yields that
\begin{equation*}
 |\theta(y_2,t)-\theta(y_1,t)|
 \leq\frac {H_0}{2}\left(\frac {p+1}{c}\right)^{\frac{2}{p+1}}|y_2-y_1|^{\frac{2}{p+1}}.
\end{equation*}
The map $\Phi(\cdot,t)$ covers the half-line, so every pair of physical points has such particle labels. If both labels exceed $a$, both scalar values are zero. If only $x_2>a$, replace that label by $a$. Its scalar value remains zero, and the corresponding physical distance decreases. The bound for the smaller distance implies the desired bound for the original distance. Thus the same H\"older estimate holds globally. \hfill\hfill$\square$\vskip12pt
\subsection{Proof of Theorem \ref{thm:precise}}
\textbf{Proof of Theorem \ref{thm:precise}.}
We divide the proof into two steps.

\textbf{Step 1. Stretching amplitude and inversion.}
Let $F(x)=\log\frac{\phi_T(x)}{x^{R_\ast-1}}$.
The terminal first integral,  \eqref{eq:HolderData} and Lemma \ref{lem:Quantitative-convergence} give
\begin{equation*}\label{eq:amplitudeDerivative}
 F'(x)
 =\frac{k(x)S_T(x)-(R_\ast-1)}{x}=O(x^{\alpha-1})~~~(x\downarrow0).
\end{equation*}
Hence, for some $d>0$ and all $0<x_1<x_2\leq d$,
\begin{align*}
 |F(x_2)-F(x_1)|
\leq\frac{C}{\alpha}(x_2^\alpha-x_1^\alpha).
\end{align*}
Thus $\displaystyle\lim_{x\downarrow0}F(x)=\ell\in\mathbb{R}$ exists.
Set $\mathcal{A}:=e^\ell>0$. Letting $x_1\downarrow0$ gives $|F(x)-\ell|\leq\frac{C}{\alpha}x^\alpha$ for any $0<x<d$, and therefore
\begin{equation*}
 \phi_T(x)=\mathcal{A}x^{R_\ast-1}\exp(O(x^\alpha))
 =\mathcal{A} x^{R_\ast-1}(1+O(x^\alpha))~~~(x\downarrow0),
\end{equation*}
which is exactly \eqref{eq:phiAsym}. Integration using \eqref{eq:PhiTerminalIntegral} yields, for small $x$,
\begin{align*}
\Phi_T(x)
&=\mathcal{A}\int_0^xz^{R_\ast-1}(1+O(z^\alpha))\,dz\\
&=\frac{\mathcal{A}} {R_\ast}x^{R_\ast}(1+O(x^\alpha)),
\end{align*}
proving \eqref{eq:PhiAsym}.

For inversion, by \eqref{eq:PhiAsym}, we can write
\begin{align}\label{eq:PhiAsym:}
y=\Phi_T(x)=\frac{\mathcal{A}}{R_\ast} x^{R_\ast}(1+e(x)),~~~|e(x)|\leq Cx^\alpha.
\end{align}
For small $x$, $|e(x)|\leq\frac12$, so
\begin{align*}
 \frac{\mathcal{A}}{2R_\ast} x^{R_\ast}\leq y\leq\frac{3\mathcal{A}}{2R_\ast} x^{R_\ast}.
\end{align*}
These inequalities bound $\frac{x}{y^{\frac{1}{R_\ast}}}$ above and below by two fixed positive constants. In particular, $e(x)=O(y^{\alpha/R_\ast})$.
Solve the same exact identity \eqref{eq:PhiAsym:} for small $x$:
\begin{eqnarray}\label{eq:xy}
\begin{split}
x&=\Big(\frac{R_\ast}{\mathcal{A}} y\Big)^{\frac{1}{R_\ast}}(1+e(x))^{-\frac{1}{R_\ast}}\\
 &=\Big(\frac{R_\ast}{\mathcal{A}} y\Big)^{\frac{1}{R_\ast}}(1+O(e(x)))\\
 &=\left(\frac{R_\ast}{\mathcal{A}} y\right)^{\frac{1}{R_\ast}}
 \bigl(1+O(y^{\frac{\alpha}{R_\ast}})\bigr).
\end{split}
\end{eqnarray}
Transport and  \eqref{eq:Taylor} then yield that
\begin{align*}
\theta_0(0)-\theta_T(y)
=-\frac 12\theta''_0(0)\left(\frac{R_\ast}{\mathcal{A}} \right)^{\frac{2}{R_\ast}}
 y^{\frac{2}{R_\ast}}\bigl(1+O(y^{\frac{\alpha}{R_\ast}})\bigr),
\end{align*}
which is \eqref{eq:thetaAsym}.

For the derivative, we  use \eqref{eq:transport}, \eqref{eq:Taylor},  \eqref{eq:phiAsym} and \eqref{eq:xy} to derive that
\begin{align*}
-\theta_T'(y)
& =\frac{-\theta'_0(x)}{\phi_T(x)}=\frac{-\theta''_0(0)x+O(x^{1+\alpha})}{\mathcal{A}x^{p_\ast}(1+O(x^\alpha))}\\
&=-\frac {\theta''_0(0)}{\mathcal{A}} x^{2-R_\ast}(1+O(x^\alpha))\\
&=-\frac {\theta''_0(0)}{\mathcal{A}} \left(\frac{R_\ast}{\mathcal{A}} y\right)^{\frac{2-R_\ast}{R_\ast}}
 \bigl(1+O(y^{\frac{\alpha}{R_\ast}})\bigr)\\
&=-\frac {\theta''_0(0)}{R_\ast} \left(\frac{R_\ast}{\mathcal{A}}\right)^{\frac{2}{R_\ast}}y^{\frac{2}{R_\ast}-1}
 \bigl(1+O(y^{\frac{\alpha}{R_\ast}})\bigr).
\end{align*}
In the last step we used
$\mathcal{A}^{-1}(R_\ast/\mathcal{A})^{2/R_\ast-1}=R_*^{-1}(R_\ast/\mathcal{A})^{2/R_\ast}$.
This verifies the coefficient in \eqref{eq:derivativeAsym}.

\textbf{Step 2. Uniform H\"{o}lder estimate.} By \eqref{eq:phiAsym}, $\phi_T(x)\geq\frac{\mathcal{A}}{2}x^{R_\ast-1}$ on $(0,d]$ for small $d$.
On $[d,a]$, the continuous ratio $\frac{\phi_T(x)}{x^{R_\ast-1}}$ has a positive minimum.
Taking the smaller of this minimum and $\mathcal{A}/2$ gives $c>0$ such that, for all $0<x\le a$ and $0\le t\le T$,
\begin{align*}
\phi(x,t)\geq\phi_T(x)\geq cx^{R_\ast-1}.
\end{align*}
The quotient $-\theta_0'(x)/x$ extends continuously to zero with value $-\theta_0''(0)$, so $H_0<\infty$.
 Apply Lemma~\ref{lem:holder} with $p=R_\ast-1$. The scalar has a uniform $C^{2/R_\ast}$ seminorm, including the terminal time. Its supremum norm is at most $\theta_0(0)$, proving the full $C^{\frac{2}{R_\ast}}$ norm bound. On the other hand, for $\frac{2}{R_\ast}<\gamma\leq1$, \eqref{eq:thetaAsym} gives
\begin{align*}
\frac{|\theta_T(y)-\theta_T(0)|}{y^\gamma}
 =-\frac {\theta''_0(0)}{2}\Big(\frac{R_\ast}{\mathcal{A}}\Big)^{\frac{2}{R_\ast}} y^{\frac{2}{R_\ast}-\gamma}(1+o(1))\longrightarrow\infty,~~~(y\downarrow0).
\end{align*}
Thus no $C^\gamma$ bound holds at the origin. \hfill\hfill$\square$\vskip12pt
\begin{remark}
For merely $C^2$ data and $0<\gamma<\frac{2}{R_\ast}$, take $p=\frac{2}{\gamma}-1>R_\ast-1$. Then the lower bound \eqref{eq:localLower} yields $\phi_T(x)\geq x^p$ on $(0,d]$ for small $d$.  Extending  the bound over $[d,a]$ by a positive minimum as above, and using time monotonicity, gives $\phi(x,t)\geq cx^p$ on $(0,a]$.
Lemma~\ref{lem:holder} proves a uniform $C^\gamma$ bound.
Without the extra hypothesis on $\theta''_0$, we obtain every subcritical exponent, but do not settle the critical endpoint for arbitrary $C^2$ data.
\end{remark}
\begin{remark}
The critical H\"older estimate and the cusp do not conflict with the classical singularity criterion.
 By \eqref{eq:transport} and the invertibility of the flow map, for every $0<t<T$,
\begin{equation*}
\|\theta_y(\cdot,t)\|_{L^\infty}=\sup_{x\geq0}\frac{-\theta'_0(x)}{\phi(x,t)}.
\end{equation*}
This norm is nondecreasing in time. It diverges at $T$ even for general $C^2$ data. Indeed, choose $0<\eta<R_\ast-2$.
By \eqref{eq:quadratic} and \eqref{eq:powersandwich}, for small $x>0$,
\begin{align*}
-\theta'_0(x)\geq-\frac{\theta''_0(0)}{2}x,~~~~~\phi_T(x)\leq x^{R_\ast-1-\eta},
\end{align*}
and hence
\[
 \frac{-\theta'_0(x)}{\phi_T(x)}
 \geq  -\frac{\theta''_0(0)}{2} x^{-(R_\ast-2-\eta)}\longrightarrow\infty,~{\rm as}~x\downarrow0.
\]
For any $L>0$, choose a fixed small $x_0>0$ with $\frac{-\theta'_0(x_0)}{\phi_T(x_0)}>2L$. By \eqref{eq:phi-pointwise-limit}, for $t$ sufficiently close to $T$,
\begin{align*}
\|\theta_y(\cdot,t)\|_{L^\infty}
 \geq\frac{-\theta'_0(x_0)}{\phi(x_0,t)}>L.
\end{align*}
This shows $\displaystyle\lim_{t\uparrow T}\|\theta_y(\cdot,t)\|_{L^\infty}=\infty$.
It explains concretely how a bounded scalar can lose classical smoothness, remain continuous, and retain a uniform fractional H\"older bound.
\end{remark}

\section{A spatial characterization of the stretching and examples}
\subsection{A spatial characterization of the terminal profile and singular time}
The elasticity equation also determines the terminal shape and singular time through a spatial boundary condition. The coefficient $k$ is computed entirely from the initial data. The boundary condition at zero is the universal value $S_\ast$, rather than the preterminal value $0$. This gives an analytic characterization using a spatial ODE; it is not a claim of an elementary closed formula for every initial profile.
\begin{proposition}\label{prop:spatialReconstruction}
There is at most one positive bounded solution $\mathfrak{S}$ on $(0,\infty)$ of
\begin{equation*}\label{eq:singularBVP}
 x\mathfrak{S}'=1-e^{\mathfrak{S}}+k(x)\mathfrak{S},\qquad
 \lim_{x\downarrow0}\mathfrak{S}(x)=S_\ast.
\end{equation*}
For the present data it exists and equals $S_T$. It determines, for $0<x\leq a$,
\begin{equation}\label{eq:reconstruct}
 \phi_T(x)=\exp\left(\int_x^a\frac{\theta'_0(z)\mathfrak{S}(z)}{\theta_0(0)-\theta_0(z)}\,dz\right),
 \qquad
 T=\frac a{\theta_0(0)}\bigl(1-e^{-\mathfrak{S}(a)}\bigr).
\end{equation}
\end{proposition}
\textbf{Proof.}
If $\mathfrak{S}_1,\mathfrak{S}_2$ are such solutions, the difference $\mathfrak{D}=:\mathfrak{S}_1-\mathfrak{S}_2$ satisfies
\begin{equation*}
 x\mathfrak{D}'=c_0(x)\mathfrak{D},\qquad
 c_0(x)=k(x)-\int_0^1
 e^{\mathfrak{S}_2(x)+v(\mathfrak{S}_1(x)-\mathfrak{S}_2(x))}\,dv.
\end{equation*}
The exponential difference formula
$e^u-e^v=(u-v)\int_0^1e^{v+w(u-v)}\,dw$
follows by integrating the derivative of $e^{v+w(u-v)}$ in $w$. It remains valid when $u=v$, so $c_0$ has no singularity when the two solutions meet.

As $x\downarrow0$, both $\mathfrak{S}_i$ tend to $S_\ast$ and $k(x)\to2$, giving $c_0(x)\to2-R_\ast<0$. On a small fixed interval choose $c_0\leq1-\frac{R_\ast}{2}$.
For $0<d<x$ there
\begin{align*}
 |\mathfrak{D}(x)|
 &=|\mathfrak{D}(d)|\exp\left(\int_d^x\frac{c_0(z)}z\,dz\right)\\
 &\leq |\mathfrak{D}(d)|\Big(\frac{d}{x}\Big)^{\frac{R_\ast}{2}-1}.
\end{align*}
Since $|\mathfrak{D}(d)|$ is bounded, the right side tends to zero as $d\downarrow0$, proving $\mathfrak{D}(x)=0$ on the small interval. At a positive label, the ODE has a continuous coefficient and a locally Lipschitz right-hand side in $\mathfrak{S}$, so ordinary uniqueness extends the equality to every finite interval. Existence in this proposition is not an independent assertion about arbitrary coefficients: the terminal flow already constructs a solution through \eqref{eq:ST} and \eqref{eq:Slimit}.

For reconstruction, integrate
$\frac{d}{dx}\log\phi_T=\frac{-\theta'_0(x)}{\theta_0(0)-\theta_0(x)}\mathfrak{S}$ from $x$ to $a$ and use $\phi_T(a)=1$. Exponentiation gives the first formula in \eqref{eq:reconstruct}. Then $\Phi_T=\int_0^x\phi_T$ reconstructs the flow map and $\theta_T=\theta_0\circ\Phi_T^{-1}$ reconstructs the scalar. At the outer label,
\[
 e^{\mathfrak{S}(a)}
 =\frac{a\phi_T(a)}{\Phi_T(a)}
 =\frac a{a-\theta_0(0)T},
\]
which gives the second formula. \hfill\hfill$\square$\vskip12pt
\subsection{An explicit admissible initial profile}
Consider
\begin{equation*}\label{eq:example}
 \theta_0(x)
 =\begin{cases}(1-x^2)^3,&0\leq x<1,\\0,&x\geq1.\end{cases}
\end{equation*}
For $0<x<1$,
\[
 \theta'_0(x)=-6x(1-x^2)^2,\qquad
 \theta''_0(x)=-6+36x^2-30x^4.
\]
At $x=1$, $\theta_0$, $\theta'_0$, and $\theta''_0$ all vanish, agreeing with their values on the zero continuation. Thus $\theta_0\in C_c^2([0,\infty))$. Its second derivative is Lipschitz on the half-line: on each side of $1$ its derivative is bounded, and the two values at the joining point agree. In particular it satisfies Theorem~\ref{thm:precise} with $\alpha=1$.
Clearly, $\theta'_0(0)=0$ and $\theta''_0(0)=-6$, and we may take $a=1$.
Expanding the polynomial gives
\begin{equation*}
\theta_0(0)-\theta_0(x)=3x^2-3x^4+x^6,\quad
 k(x)=\frac{6(1-x^2)^2}{3-3x^2+x^4}~~~(0<x<1).
\end{equation*}
Direct differentiation yields
\begin{equation*}
k'(x)=-\frac{12x(1-x^2)(3-x^2)}{(3-3x^2+x^4)^2}<0~~~(0<x<1).
\end{equation*}
Hence $0<k(x)<2$ there.
Outside the support of $\theta'_0$, $k=0$, while $k\to2$ at zero; therefore $K=2$.
The bounds in Theorem~\ref{thm:needle} become
\begin{equation*}\label{eq:exampleLower}
 \phi(x,t)\geq (\theta_0(0)-\theta_0(x))^{\log R_\ast},\qquad
 \phi(x,t)\geq x^{R_\ast-1}
 \quad(0<x\leq1,\ 0\leq t\leq T).
\end{equation*}
Both statements include the terminal time by taking limits. The terminal scalar has the precise exponent $\frac{2}{R_\ast}$ and a positive finite amplitude by Theorem~\ref{thm:precise}. The amplitude is determined by the reconstructed terminal stretching, not by a numerical fit of a log-log graph.

For the singular time, \eqref{eq:Btime} and Lemma \ref{singular-time} give
\begin{equation*}
 B=6\int_0^1(1-x^2)^2\,dx=\frac{16}{5},
 \qquad T\geq\frac{5}{16}.
\end{equation*}
At the outer label, $\phi(1,t)=1$, $\Phi(1,t)=1-t$, and
$R(1,t)=\frac{1}{1-t}\leq R_\ast$.
Passing to the terminal limit yields
\begin{equation*}
 \frac5{16}\leq T\leq1-\frac1{R_\ast}.
\end{equation*}
Numerically, the upper endpoint is approximately $0.7153318630$, and the lower endpoint is $0.3125$. These are elementary bounds, not the exact singular time, which is characterized by  \eqref{eq:reconstruct}.
\subsection{An exactly quadratic maximum giving an exact local terminal power}
Such admissible profiles can be constructed explicitly by an integral. Choose a smooth nonnegative cutoff $\chi$ that equals $1$ on $[0,d]$ and vanishes on $[a,\infty)$, with $0<d<a$. For any $b>0$, we define
\begin{align*}
\theta_0(x)=b\int_x^\infty z\chi(z)\,dz.
\end{align*}
Then $\theta_0\geq0$, $\theta'_0(x)=-bx\chi(x)\leq0$, and the profile is smooth and compactly supported, with $\theta''_0(0)=-b<0$. On $[0,d]$, $\theta_0(x)=\theta_0(0)-\tfrac b2x^2$, so $k(x)=2$ on $(0,d]$. The terminal equation there is autonomous in $s=\log x$:
\begin{equation*}
 \frac{dS_T}{ds}=1-e^{S_T}+2S_T,\qquad S_T\to S_\ast\quad(s\to-\infty).
\end{equation*}
The constant $S_\ast$ is a solution with the required past limit. The uniqueness argument in Proposition~\ref{prop:spatialReconstruction}, restricted to $(0,d]$, shows that it is the only one. Equivalently, the variation-of-constants formula \eqref{ODE:solution} has zero forcing in this interval and its bounded past boundary term vanishes. Hence $S_T\equiv S_\ast$.
The first integral now gives
\begin{align*}
\frac{\phi_T'(x)}{\phi_T(x)}=\frac{2S_\ast}{x}=\frac{R_\ast-1}{x}.
\end{align*}
For some $\mathcal{A}>0$, therefore,
\begin{equation*}
 \phi_T(x)=\mathcal{A}x^{R_\ast-1},\qquad
 \Phi_T(x)=\frac {\mathcal{A}}{R_\ast}x^{R_\ast},\qquad
 \theta_0(0)-\theta_T(y)=\frac b2\left(\frac{R_\ast}{\mathcal{A}}\right)^{\frac{2}{R_\ast}}y^{\frac{2}{R_\ast}}
\end{equation*}
for $0<x\leq d$ and $0<y\leq\Phi_T(d)$. The exterior initial profile can affect $\mathcal{A}$ and $T$, but the  exponent and exact local power follow from the quadratic patch. No remainder term is needed in this case.
\section{Appendix: An independent two-point exclusion of a collapsed interval}
\label{appendix}
The no-needle conclusion can also be proved without the spatial first integral, the constant elasticity barrier, or the selected exponent.
In this appendix, we give an independent proof of excluding the potential needle-like singularity, using only the stretching equation, its two monotonicities, and the speed bound derived in Subsection~\ref{subsec:flow}.
The terminal limits needed to discuss a possible collapse already follow from $0<\varphi\le1$ and monotone decrease in time, together with dominated convergence for $\Phi$.
Thus this argument does not assume the positive terminal power lower bound it is intended to establish.
\begin{proposition}\label{prop:needle-exclusion}
The needle-like singularity \eqref{Potential-Needle} in Lemma \ref{cusp-needle} is impossible.
\end{proposition}
\textbf{Proof.}
We divide the argument into two steps.

\textbf{Step 1. $\Phi_T(x)>0$ for every $x>0$.}
Suppose $\Phi_T(x_0)=0$ for some $x_0>0$. Nonnegativity and label monotonicity imply $\Phi_T(x)=0$ for all $0\leq x\leq x_0$.
Integrate \eqref{eq:speed} from $t$ to $s<T$:
\begin{align*}
(\theta_0(0)-\theta_0(x))(s-t)\leq\Phi(x,t)-\Phi(x,s)\leq \theta_0(0)(s-t).
\end{align*}
Let $s\uparrow T$. Tthe hypothesized zero terminal value gives
\begin{equation}\label{eq:collapseSpeed}
 (\theta_0(0)-\theta_0(x))(T-t)\leq\Phi(x,t)\leq \theta_0(0)(T-t)
 \qquad(0<x\leq x_0).
\end{equation}
Choose fixed labels $0<x_1<x_2<x_0$ in the region where $\theta'_0(x)<0$. This is possible because $\theta'_0(x)=\theta''_0(0)x+o(x)<0$ near the origin. Then $\theta_0(0)>\theta_0(x_1)>\theta_0(x_2)$.
We bound the stretching ratio in two incompatible ways. First, label monotonicity of $\phi(\cdot,t)$ yields that
\begin{align*}
\Phi(x_1,t)=\int_0^{x_1}\phi(z,t)\,dz
 \leq x_1\phi(x_1,t),
\end{align*}
and
\begin{align*}
 \Phi(x_0,t)-\Phi(x_2,t)=\int_{x_2}^{x_0}\phi(z,t)\,dz
 \geq(x_0-x_2)\phi(x_2,t).
\end{align*}
Combining these two comparisons with \eqref{eq:collapseSpeed} gives that
\begin{align*}
 \phi(x_1,t)
 \geq\frac{\theta_0(0)-\theta_0(x_1)}{x_1}(T-t),
 ~~~~\phi(x_2,t)\leq\frac {\theta_0(0)}{x_0-x_2}(T-t).
\end{align*}
Thus the ratio has a time-independent bound:
\begin{equation}\label{eq:ratioBound}
 \frac{\phi(x_2,t)}{\phi(x_1,t)}
 \leq\frac{x_1\theta_0(0)}{(x_0-x_2)(\theta_0(0)-\theta_0(x_1))}.
\end{equation}
Second,  by \eqref{eq:log-stretching} and \eqref{eq:collapseSpeed}, we have
\begin{equation*}
 \frac d{dt}\log\frac{\phi(x_2,t)}{\phi(x_1,t)}
 =\int_{x_1}^{x_2}\frac{-\theta'_0(z)}{\Phi(z,t)}\,dz
 \geq\frac{\theta_0(x_1)-\theta_0(x_2)}{\theta_0(0)}\frac{1}{T-t}.
\end{equation*}
Integrate from a fixed $t_0<T$ to $t<T$.
Therefore
\begin{equation*}
\frac{\phi(x_2,t)}{\phi(x_1,t)}
 \geq\frac{\phi(x_2,t_0)}{\phi(x_1,t_0)}\Big(\frac{T-t_0}{T-t}\Big)^{\frac{\theta_0(x_1)-\theta_0(x_2)}{\theta_0(0)}}.
\end{equation*}
The right-hand side  tends to $+\infty$ as $t\uparrow T$. The ratio cannot both diverge and remain bounded by \eqref{eq:ratioBound}. This contradiction shows $\Phi_T(x)>0$ for every positive label.
It also gives positivity of terminal stretching at every positive label. Monotonicity in the label gives
\begin{align*}
\phi(x,t)\geq\phi(x/2,t)\geq\frac{\Phi(x/2,t)}{x/2}.
\end{align*}
Pass to the terminal limit to obtain
\begin{align*}
\phi_T(x)\geq\frac{\Phi_T(x/2)}{x/2}>0\qquad(x>0).
\end{align*}
This independently verifies the central noncollapse mechanism.

\textbf{Step 2. Needle exclusion.}  For any $\eta>0$, continuity of the initial data allows us to choose $\delta>0$ sufficiently small that
\begin{align*}
0<\theta_0(0)-\theta_0(\delta)<\eta.
\end{align*}
By \textbf{Step 1}, $d:=\Phi_T(\delta)>0$. Monotonicity of $\Phi(\delta,t)$ gives $\Phi(\delta,t)\geq d$ for any $0\leq t<T$.
Thus, for $y\in(0,d)$, the inverse label $x=\Phi^{-1}_t(y)$ lies below $\delta$. Transport and the monotonicity of $\theta_0$ imply $\theta_0(\delta)\leq\theta(y,t)\leq\theta_0(0)$. Taking the terminal limit, whose existence is recalled in Lemma \ref{cusp-needle}, yields
\begin{align*}
0\leq\theta_0(0)-\theta_T(y)\leq\theta_0(0)-\theta_0(\delta)<\eta~~~~(0<y<d).
\end{align*}
Since $\eta$ is arbitrary, $\displaystyle\lim_{y\downarrow0}\theta_T(y)=\theta_0(0)$.
\hfill\hfill$\square$\vskip12pt

\subsection*{Acknowledgment}
\addcontentsline{toc}{section}{Acknowledgments} \hskip\parindent
Y. Li was supported by the National Natural Science Foundation of China (Grant No. 12301263).
W. Zhang was partially supported by the National Natural Science Foundation of China (Grant Nos. 12501301, 12671256).



\bigskip
\noindent{\bf  Data Availability} Data sharing is not applicable to this article as no datasets were generated or analysed during the current study.

\bigskip
\noindent{\bf Declarations}

\bigskip
\noindent{\bf Conflict of interest}  The authors declare that they have no conflicts of interest related to this work.

\end{document}